\documentclass{amsart}

\title[Axioms and principles of linear orders and rigid graphs]%
      {Axioms and principles of\\linear orders and rigid graphs}

\author[ChatGPT]{ChatGPT}

\author[Ju]{Daheng Ju}
 \address[Daheng Ju]
         {Department of Philosophy and Religious Studies, Peking University, 5 Yiheyuan Road, Beijing, 100871 China}
 \email{judaheng@pku.edu.cn}

\usepackage{amsmath,amsfonts,amssymb}
\usepackage{enumitem}
\usepackage{tikz}
\usetikzlibrary{arrows.meta}
\usepackage[hidelinks]{hyperref}
\hypersetup{
  pdftitle={Axioms and principles of linear orders and rigid graphs},
  pdfauthor={},
  pdfsubject={Weak forms of choice and foundation},
  pdfkeywords={ordering principle, rigid relation principle, symmetric extensions, Quine atoms}
}

\newtheorem*{main}{Main Theorem}
\newtheorem{theorem}{Theorem}
\newtheorem{lemma}{Lemma}
\newtheorem{definition}{Definition}
\newtheorem{corollary}{Corollary}
\newtheorem{fact}{Fact}

\renewcommand{\emptyset}{\varnothing}
\newcommand{\ZF}{\mathsf{ZF}}
\newcommand{\ZFC}{\mathsf{ZFC}}
\newcommand{\AF}{\mathsf{AF}}
\newcommand{\LOP}{\mathsf{LOP}}
\newcommand{\ALO}{\mathsf{ALO}}
\newcommand{\RGP}{\mathsf{RGP}}
\newcommand{\ARG}{\mathsf{ARG}}
\newcommand{\KWP}{\mathsf{KWP}}
\newcommand{\V}{\mathbf{V}}
\newcommand{\M}{\mathbf{M}}
\newcommand{\N}{\mathbf{N}}
\newcommand{\PP}{\mathbb{P}}
\newcommand{\Q}{\mathbb{Q}}
\newcommand{\Pow}{\mathcal{P}}
\newcommand{\G}{\mathcal{G}}
\newcommand{\HS}{\mathrm{HS}}
\newcommand{\rec}{\mathcal{R}}
\newcommand{\BB}{\mathcal{B}}
\newcommand{\seq}[1]{\langle #1\rangle}
\newcommand{\fin}[1]{[#1]^{<\omega}}
\newcommand{\cat}{{}^{\frown}}
\newcommand{\ind}{\mathbf{1}}
\newcommand{\forces}{\Vdash}
\newcommand{\res}{\mathbin{\upharpoonright}}
\newcommand{\DOI}[1]{\href{https://doi.org/#1}{\textsc{doi}~\nolinkurl{#1}}}
\newcommand{\arXiv}[1]{\href{https://arxiv.org/abs/#1}{arXiv\char58\nolinkurl{#1}}}
\DeclareMathOperator{\Con}{Con}
\DeclareMathOperator{\trcl}{trcl}
\DeclareMathOperator{\Aut}{Aut}
\DeclareMathOperator{\Sym}{Sym}
\DeclareMathOperator{\fix}{fix}
\DeclareMathOperator{\ran}{ran}
\DeclareMathOperator{\tp}{tp}
\DeclareMathOperator{\lh}{lh}
\DeclareMathOperator{\kerq}{ker}
\DeclareMathOperator{\id}{id}
\DeclareMathOperator{\rk}{rk}

\begin{document}

\begin{abstract}
For each of two classes of structures, linear orders and rigid
graphs, we can ask whether every set carries a structure in the class
and whether every set is equipotent to a set of mutually
non-isomorphic structures in the class. We determine all
the propositional relations among the four propositions over $\mathsf{ZF}$
minus the axiom of foundation. Assuming the consistency of $\mathsf{ZF}$,
exactly eight of the sixteen combinations are consistent, six of
them with foundation. The proofs were generated by ChatGPT.
\end{abstract}

\maketitle
\tableofcontents

\section{Introduction}\label{intro}

Suppose that $<$ is a well-ordering of $X$. Then the well-orders
\[
                  (\{y\in X\mid y<x\},<),\qquad x\in X,
\]
are mutually non-isomorphic. Conversely, if $X$ is equipotent to a set
of mutually non-isomorphic well-orders, we may well-order $X$ by
comparing their order types. Thus the following two assertions about
a set $X$ are equivalent when $\mathcal C$ is the class of well-orders.
\begin{enumerate}[label=(\roman*)]
\item There is a structure in $\mathcal C$ with domain $X$.
\item $X$ is equipotent to a set of mutually non-isomorphic members
of $\mathcal C$.
\end{enumerate}
What happens if we take for $\mathcal C$ the class of linear orders
or the class of rigid graphs?

We use strict linear orders. A graph is a pair $(V,E)$ with
$E\subseteq V^2$, so we allow directed edges and loops. A structure
is rigid if its only automorphism is the identity.

\begin{definition}\label{four}
We consider the following four propositions, each of which is to hold
for every set $X$.
\begin{enumerate}[label=\textup{(\arabic*)}]
\item The \emph{linear order principle} $(\LOP)$. There is a linear
order on $X$.
\item The \emph{axiom of linear order} $(\ALO)$. $X$ is equipotent to
a set of mutually non-isomorphic linear orders.
\item The \emph{rigid graph principle} $(\RGP)$. There is a rigid
graph on $X$.
\item The \emph{axiom of rigid graphs} $(\ARG)$. $X$ is equipotent to
a set of mutually non-isomorphic rigid graphs.
\end{enumerate}
\end{definition}

Of these, $\LOP$ is the familiar ordering principle $(\mathsf{OP})$,
$\ALO$ was introduced in \cite{LO}, $\RGP$ is the rigid relation
principle $(\mathsf{RR})$ of Hamkins and Palumbo \cite{HP}, and
$\ARG$ is (equivalent with) $\mathsf{AR}$ of Chen and Ju \cite{CJ}.

Write $\ARG(X)$ for the assertion that there is a family
$(G_x)_{x\in X}$ of rigid graphs with $G_x\cong G_y$ iff $x=y$.
We use $\ALO(X)$ similarly. These families consist of actual
structures.

$\ZF^-$ is obtained from $\ZF$ by deleting only
the axiom of foundation $\AF$. In particular we retain power set
and replacement, without adding collection. In the following table, $1$ stands for
truth and $0$ for falsity.

\pdfbookmark[2]{Main Theorem}{classification}
\begin{main}
In $\ZF^-$ we have
\[
   \LOP\ \Longrightarrow\ \ALO,\qquad
   \LOP\ \Longrightarrow\ \ARG,\qquad
   \RGP\ \Longrightarrow\ \ARG.
\]
If $\ZF$ is consistent, these three implications give all the
propositional consequences of $\ZF^-$ in the four propositions.
More precisely, each of the following rows is consistent with
$\ZF^-$, and exactly the first six are consistent with $\ZF$.
\begin{center}
\normalfont
\renewcommand{\arraystretch}{1.11}
\begin{tabular}{c|cccc|l}
\hline
Row & $\LOP$ & $\ALO$ & $\RGP$ & $\ARG$ & Model\\
\hline
1 & 1 & 1 & 1 & 1 & \hyperref[proofmain]{Any model of $\ZFC$}\\
2 & 1 & 1 & 0 & 1 & \hyperref[rowtwo]{Ordered blocks with generic enumerations}\\
\hline
3 & 0 & 1 & 1 & 1 & \hyperref[fourmodels]{Two levels, with a graph and local orders}\\
4 & 0 & 1 & 0 & 1 & \hyperref[two]{Two levels, membership alone}\\
5 & 0 & 0 & 1 & 1 & \hyperref[three]{Three levels, with a graph and local orders}\\
6 & 0 & 0 & 0 & 1 & \hyperref[rigid]{Three levels, membership alone}\\
\hline
7 & 0 & 1 & 0 & 0 & \hyperref[seven]{A tree with rational translations}\\
8 & 0 & 0 & 0 & 0 & \hyperref[end]{Quine atoms with the full symmetric group}\\
\hline
\end{tabular}
\end{center}
\end{main}

Hamkins and Palumbo \cite{HP} asked whether $\mathsf{OP}$ and
$\mathsf{RR}$ can be separated. See also
\cite[Section~6, Problem~1]{HT}. Rows 2 and 5 give both separations
in $\ZF$. By row 3, even $\ALO+\RGP$ does not imply $\LOP$ in $\ZF$.

The implication from $\LOP$ to $\ALO$ and the consistency of
$\ALO+\neg\LOP$ and of $\neg\ALO$ with $\ZF$ were proved in
\cite{LO}. For rigid graphs the difference between (3) and (4)
is whether $X$ must be the whole vertex set or may be a subset
of it (Lemma~\ref{wrr}).

In Section~\ref{positive} we use the colored trees of \cite{LO}
to derive $\ARG$ from $\LOP$. For row 2 we use a sequence of countable
dense linear orders with no choice function. Varying two features
of one symmetric system gives rows 3--6. For row 7 we use a tree
of Quine atoms. Every set involves only finitely many levels.
The next level supplies linear orders for its elements. Yet the
set of children of the root admits no injection into the vertex
set of a rigid graph.

\section{Linear orders and rigid graphs from colored trees}\label{positive}

We work in $\ZF^-$. We use the following result of Chen and Ju
for a fixed set $X$. They state Theorem~9 for accessible pointed
graphs. The conversions to and from ordinary directed graphs in
the proof of their Theorem~10 preserve rigidity.

\begin{lemma}[{\cite[Theorem~9 and proof of Theorem~10]{CJ}}]\label{wrr}
For every set $X$, $\ARG(X)$ holds iff $X$ admits an injection
into the vertex set of a rigid graph.
\end{lemma}

The assertion that every set admits such an injection is the weak
rigid relation principle $(\mathsf{WRR})$. Under $\RGP$ we may take the graph on
$X$ itself. Under $\AF$ we may take membership on $\trcl(\{X\})$,
which is rigid by set induction and extensionality. Thus either
hypothesis implies $\ARG$.

Write $[X]^{\leq\aleph_0}=\{A\subseteq X\mid A\hookrightarrow\omega\}$.

\begin{theorem}\label{oneconstruction}
If $[X]^{\leq\aleph_0}$ is linearly orderable, then $\ALO(X)$ and $\ARG(X)$ hold.
\end{theorem}

The first assertion is \cite[Theorem~1]{LO}. For the second we
use the following property of the colored trees constructed there.

\begin{lemma}[{\cite[Section~2, Lemma~1]{LO}}]\label{trees}
Suppose that $[X]^{\leq\aleph_0}$ can be linearly ordered. Let
$T=X^{<\omega}\cup X^\omega$ be ordered by proper initial segment.
There is a family $(c_x)_{x\in X}$ of colorings $c_x:T\to\omega$
such that the color of a node determines its length and the
colored trees $T_x=(T,c_x)$ are pairwise non-isomorphic.
\end{lemma}

\begin{proof}[Proof of Theorem~\ref{oneconstruction}]
Let $Y$ be the disjoint union of the $T_x$'s of Lemma~\ref{trees}
and put $c(x,s)=c_x(s)$. Draw an edge from each node to each of
its proper extensions in the same tree. Add the edges
\[
          (x,s\cat\seq y)\longrightarrow(y,\emptyset)
             \qquad(x,y\in X,\ s\in X^{<\omega}).
\]
Call these the $R$-edges (Figure~\ref{fig:roots}).

\begin{figure}[ht]
\centering
\begin{tikzpicture}[x=1cm,y=1cm,>=Stealth,
  pt/.style={circle,inner sep=0pt,minimum size=3.5pt,fill=black},
  every node/.style={font=\small}]
  \node[pt,label=above:{$(y,\emptyset)$}] (y) at (-3.35,0) {};
  \node[pt,label=above:{$(x,\emptyset)$}] (x) at (0,0) {};
  \node[pt,label=above:{$(z,\emptyset)$}] (z) at (3.35,0) {};
  \node[pt,label=right:{$(x,s)$}] (s) at (0,-.77) {};
  \node[pt,label=below:{$(x,s\cat\seq y)$}] (a) at (-1.27,-1.55) {};
  \node[pt,label=below:{$(x,s\cat\seq z)$}] (b) at (1.27,-1.55) {};
  \draw[densely dotted] (x)--(s);
  \draw (a)--(s)--(b);
  \draw[->] (a) to[bend left=20] (y);
  \draw[->] (b) to[bend right=20] (z);
  \node at (-2.84,-1.06) {$R$};
  \node at ( 2.84,-1.06) {$R$};
\end{tikzpicture}
\caption{Two immediate successors of $(x,s)$ point to different roots.}
\label{fig:roots}
\end{figure}
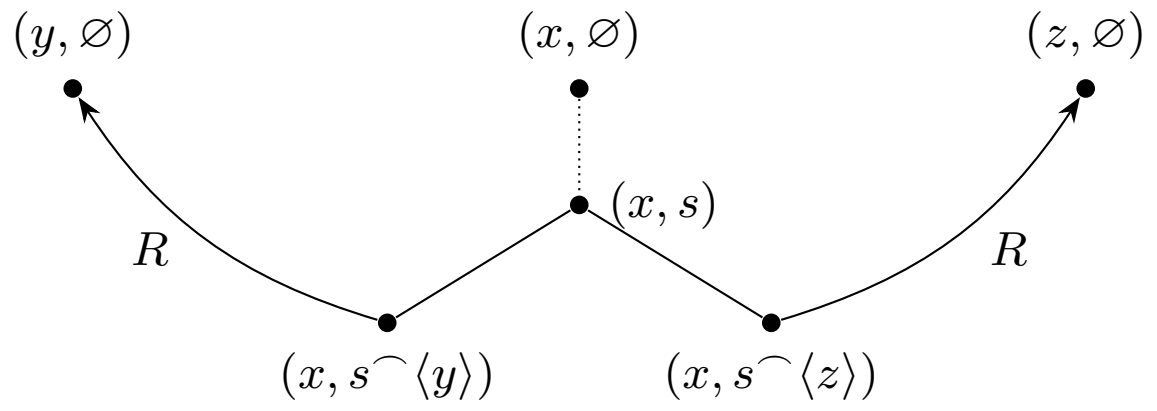

Adjoin a disjoint copy of $(\omega,\leq)$ and add $u\to c(u)$ for each $u\in Y$.

Only the natural numbers have loops, so every automorphism fixes
them pointwise. The unique edge from each node to $\omega$ gives
its color and hence its length. Within $Y$ the $R$-edges are exactly
those ending at roots. The other edges give the tree orders.

An automorphism sending $(x,\emptyset)$ to $(y,\emptyset)$ thus
induces an isomorphism of the colored trees $T_x$ and $T_y$.
By Lemma~\ref{trees} every root is fixed. Distinct children of
a node point to distinct roots, so all finite nodes are fixed by
induction. Each infinite node is determined by its finite predecessors.
The graph is rigid. Apply Lemma~\ref{wrr} to $x\mapsto(x,\emptyset)$.
\end{proof}

Applying $\LOP$ to $[X]^{\leq\aleph_0}$ gives the following corollary.

\begin{corollary}\label{pos}
$\ZF^-+\LOP\vdash\ALO\land\ARG$.
\end{corollary}

We record two further results on linear orders for use in
Sections~\ref{linear} and~\ref{tree}.

\begin{lemma}[{\cite[Lemma~2]{LO}}]\label{colors}
To every linear order $I$ with a coloring $c:I\to\omega$ we can
uniformly assign a linear order $L(I,c)$ so that an isomorphism of
the resulting orders induces a color-preserving isomorphism of the
original ones.
\end{lemma}

The second Kinna--Wagner principle $\KWP_2$ asserts that every set
admits an injection into $\Pow(\Pow(\alpha))$ for some ordinal
$\alpha$.

\begin{fact}[{\cite[Theorem~2]{LO}}]\label{kwp}
$\ZF^-+\KWP_2\vdash\ALO$.
\end{fact}

\section{Supports of names and of their values}\label{supports}

For the next two constructions take a ground model $\V$ of $\ZFC$.
We recall the conventions concerning symmetric extensions and prove
two lemmas which will be used in both constructions.

Let $\G$ be a group of permutations of a set $I$, acting on a forcing
notion $\PP$ by automorphisms. For $S\in\fin I$ write
\[
                 \fix(S)=\{g\in\G\mid g\res S=\id_S\}.
\]
The groups $\fix(S)$ generate a normal filter of subgroups, since
their finite intersections are of the same form and
$g\fix(S)g^{-1}=\fix(g[S])$. We write names as sets of pairs
$(p,\sigma)$ and put
$g\tau=\{(gp,g\sigma)\mid(p,\sigma)\in\tau\}$. A finite set $S$
supports $\tau$ if every $g\in\fix(S)$ fixes $\tau$. Let $\HS$
consist of the names which have finite supports and all of whose
subnames, hereditarily, have finite supports. If $G$ is $\PP$-generic
over $\V$, then
\[
                  \N=\{\tau^G\mid\tau\in\HS\}
\]
is a transitive model of $\ZF$ between $\V$ and $\V[G]$. We use the
usual symmetric extension theorem in this form
\cite[Theorem~2.7]{KS}. Throughout, $\forces$ denotes ordinary
forcing over $\V$. In particular,
\[
             p\forces\varphi(\bar\tau)
             \quad\Longleftrightarrow\quad
             gp\forces\varphi(g\bar\tau).
\]
In our forcings compatible conditions $p,q$ have a common extension
$p\cup q$ weaker than every other common extension.

Fix an ordinal $\alpha$. Put
\[
       X_\alpha=\{\tau^G\mid\tau\in\HS,\ \rk(\tau)<\alpha\},
\]
where $\rk$ is the rank of a name. Every $X\in\N$ is included in
some $X_\alpha$, as is its transitive closure. We shall say that
$S$ \emph{represents} $x$ if $x=\tau^G$ for some such $\tau$
supported by $S$. The bound $\alpha$ will always be kept fixed
when we compare two representations. Two names with the same value can have quite different supports.

\begin{lemma}\label{patch}
Let $p\in G$, $\tau\in\HS$, and let $H$ be a subgroup of $\G$
containing some $\fix(S)$. Suppose that for every $h\in H$,
\begin{equation}\label{compatible}
 p\text{ and }hp\text{ are compatible}\quad\Longrightarrow\quad
                  p\cup hp\forces\tau=h\tau .
\end{equation}
Then $\tau^G$ has a name in $\HS$ fixed by $H$ and of rank at
most $\rk(\tau)$.
\end{lemma}
\begin{proof}
Let $\tau\res p$ consist of the pairs $(r\cup p,\sigma)$ with
$(r,\sigma)\in\tau$ and $r$ compatible with $p$. Take the name
\[
                    \nu=\bigcup_{h\in H} h(\tau\res p).
\]
It is fixed by $H$ and all its immediate subnames are hereditarily
symmetric. The term with $h=\id$ gives $\tau^G$. A term for $h$
can contribute a member only if $hp\in G$, in which case
$p\cup hp\in G$ and $(h\tau)^G=\tau^G$ by \eqref{compatible}.
Thus $\nu^G=\tau^G$. The construction does not increase the rank.
\end{proof}

In both applications we shall have names $\dot a_i\in\HS$ for
pairwise distinct objects $a_i$, $i\in I$, satisfying
$g\dot a_i=\dot a_{gi}$. For $S\subseteq I$ and a tuple $\bar i$
of indices write
\[
          \widehat S=\{a_i\mid i\in S\},\qquad
          \widehat{\bar i}=\seq{a_{i_j}\mid j<\lh(\bar i)}.
\]
The map $i\mapsto a_i$ need not belong to $\N$.

\begin{lemma}\label{records}
There are an ordinal $\theta$ and a relation
\[
       \rec_\alpha\subseteq X_\alpha\times\theta
                            \times(\widehat I)^{<\omega}
\]
in $\N$ with the following properties.
\begin{enumerate}[label=\textup{(\roman*)}]
\item For a tuple $\bar i$ listing $S$ without repetitions,
$(x,\xi,\widehat{\bar i})\in\rec_\alpha$ for some $\xi$ iff
$S$ represents $x$. No other tuples occur.
\item The last two coordinates of a record determine its first
coordinate.
\item $\rec_\alpha$ has a name with empty support.
\end{enumerate}
\end{lemma}

\begin{proof}
In $\V$ consider all pairs $(\tau,\bar i)$ where
$\tau\in\HS$ has rank less than $\alpha$ and $\bar i$ enumerates a
finite support of $\tau$ without repetitions. Well-order the set
of orbits of these pairs under $\G$, and let $\theta$ be its order
type. For each such pair, with orbit number $\xi$, include the record
\[
                       (\tau^G,\xi,\widehat{\bar i}).
\]
Use the canonical name of the triple with the largest condition.
The resulting name is fixed by $\G$, as a permutation carries a pair
to one in the same orbit. This proves (i) and (iii) and also shows
that $X_\alpha\in\N$. If two records agree in their last two
coordinates, the tuples of indices are identical. A permutation
carrying the first pair to the second therefore fixes the first
name, since it fixes its support pointwise. This proves (ii).
\end{proof}

Notice that the well-ordering used here is chosen in $\V$. In $\N$
we shall use only the relation $\rec_\alpha$. In particular, all
choices of a least ordinal in this relation will be made in $\N$.

\section{Ordered blocks with generic enumerations}\label{blocks}

\begin{theorem}\label{rowtwo}
$\Con(\ZF)\Longrightarrow\Con(\ZF+\LOP+\neg\RGP)$.
\end{theorem}

We want a linearly ordered set $A$ on which no binary relation is
rigid. An order preserving permutation of a block of $A$ will do,
provided it belongs to the model and preserves the given relation.
For the first requirement we make each block countable. For the
second we arrange that a relation on $A$ can use the enumerations
of only finitely many blocks.

For $n<\omega$ let $I_n$ and $J_n$ be disjoint copies of $\Q$
and $\omega$, respectively, with all the copies disjoint. Give
$I_n$ the order of $\Q$. Write $I=\bigcup_n I_n$, $J=\bigcup_n J_n$,
and put $b(i)=n$ for $i\in I_n\cup J_n$. The index set of
Section~\ref{supports} is now $I\cup J$.

A condition $p$ assigns to every $j\in J_n$ two finite partial maps
\[
          s_j^p:\omega\rightharpoonup 2,\qquad
          u_j^p:\omega\rightharpoonup I_n,
\]
where $u_j^p$ is one-to-one. Both maps are empty for all
but finitely many $j$. We order conditions by extension, the stronger condition
giving more information. For $F\subseteq J$ let $p\res F$ keep
only the information at indices in $F$. The group is
\[
         \G=\prod_{n<\omega}\Aut(I_n,<)\ \times\
                           \prod_{n<\omega}\Sym(J_n).
\]
For $h=(g,\pi)$ put
$s_{\pi j}^{hp}=s_j^p$ and $u_{\pi j}^{hp}=g\circ u_j^p$.
A support will be written as $(E,F)$, where $E\in\fin I$ and
$F\in\fin J$. Write $H(E,F)=\fix(E\cup F)$.

Let $G$ be generic and $\N$ the corresponding symmetric extension.
Put $r_j=\{k\mid (\exists p\in G)\ s_j^p(k)=1\}$ and
$u_j=\bigcup_{p\in G}u_j^p$.
The $r_j$'s are distinct infinite subsets of $\omega$, and every
$u_j$ is a bijection from $\omega$ onto $I_{b(j)}$. Indeed we can
put arbitrarily many ones in a row, give two rows different values
at a fresh coordinate, and extend a finite injection to include any specified argument or value.
For $i\in I_n$ put
\[
 \begin{aligned}
 a_i&=\{r_j\mid j\in J_n,\ u_j(0)=i\},&
 A_n&=\{a_i\mid i\in I_n\},\\
 A&=\bigcup_{n<\omega}A_n,& D&=\{r_j\mid j\in J\}.
 \end{aligned}
\]
The sets $a_i$ are disjoint and nonempty, since a fresh $j$ can
always be used to prescribe $u_j(0)=i$. Order $A$ by the block
number and within each block by the order on $I_n$. Denote this
order by $<_A$. For $j\in J_n$ put
\[
                         e_j(k)=a_{u_j(k)}.
\]

Here is the reason for using two kinds of indices. For $h=(g,\pi)$
the canonical names satisfy
\begin{equation}\label{namesblocks}
       h\dot a_i=\dot a_{gi},\qquad
       h\dot r_j=\dot r_{\pi j},\qquad
       h\dot e_j=\dot e_{\pi j}.
\end{equation}
Indeed, use $(p,\dot r_j)$ in $\dot a_i$ whenever $u_j^p(0)=i$,
and use the name of $(k,a_i)$ with $p$ in $\dot e_j$ whenever
$u_j^p(k)=i$. In the last equality of \eqref{namesblocks}, the
action on the values of $u_j^p$ is exactly the action on the
subscripts of the $\dot a_i$'s. Thus $\dot e_j$ is supported by
$(\emptyset,\{j\})$. All these names are in $\HS$, and the names
of $A,D,<_A$ and $(A_n)_{n<\omega}$ have empty support.
In particular every $A_n$ has an enumeration in $\N$.

\begin{lemma}\label{restblocks}
If the parameters of $\varphi$ are names supported by $(E,F)$
and $p\forces\varphi$, then $p\res F\forces\varphi$.
\end{lemma}
\begin{proof}
Otherwise let $q\leq p\res F$ force $\neg\varphi$. Fix every point
index and all of $F$, and move the remaining enumeration indices
used by $p$ to fresh indices in their blocks, avoiding $q$.
The image of $p$ is compatible with $q$ and still forces $\varphi$.
\end{proof}

\begin{lemma}\label{norigidblock}
In $\N$, for every ordinal $\lambda$ and every
$R\subseteq\lambda\times A^{<\omega}$ there is a nonidentity
permutation $f$ of $A$ such that
\[
       (\xi,\bar a)\in R\quad\Longleftrightarrow\quad
       (\xi,f\bar a)\in R
\]
for all $\xi<\lambda$ and $\bar a\in A^{<\omega}$.
\end{lemma}
\begin{proof}
Take a support $(E,F)$ of a name for $R$ and choose
$m\notin b[E]\cup b[F]$. Suppose $\bar a,\bar a'$ agree outside
$A_m$ and have, at the same positions inside $A_m$, tuples with
the same equalities and order relations. There is a ground model
order automorphism of $I_m$ taking the first tuple of indices to
the second. Indeed, the tuples of indices are finite and the order
of the rationals is homogeneous. Extend it by the identity on all
other blocks and on $J$.

If $(\xi,\bar a)\in R$, take $p\in G$ forcing this statement with
the canonical names for the tuple. They require only point indices,
so Lemma~\ref{restblocks} gives the same assertion with $p\res F$.
Our automorphism fixes this condition and the name for $R$. Thus
$p\res F$ also forces $(\xi,\bar a')\in R$. Apply the inverse for
the converse.

Now work in $\N$. Using one enumeration of $A_m$, construct a
nonidentity order automorphism of this block by back and forth.
Start by taking one point to a different point. At each step use
the first available point in the enumeration. Density and the
absence of endpoints ensure that the construction succeeds. Extend
it by the identity elsewhere. The preceding argument applies to
every finite tuple and yields the required permutation.
\end{proof}

Consequently $A$ carries no rigid binary relation. This argument
also shows that any subset of $A$ contains either all or none of each
block with finitely many exceptions. In particular we cannot choose
a point from each $A_n$.

It remains to prove $\LOP$ for \emph{all} sets in $\N$. There is
a difficulty in using the intersection of two supports. For example,
$a_i$ can be represented by the point index $i$, or by one enumeration
index $j$ of its block, using $a_i=e_j(k)$ for a suitable $k$.
Yet no name with empty support can have value $a_i$. Otherwise
Lemma~\ref{restblocks} would make the largest condition force equality
with $\dot a_i$, and we could move $i$ to another point. We first
minimize the set of enumeration indices, allowing the set of point
indices to grow. As in Section~\ref{supports} we fix a rank bound
$\alpha$.

\begin{lemma}\label{minf}
If $(E,F)$ and $(E',F')$ represent $x$, then so does
$(E_0,F\cap F')$ for some finite $E_0\subseteq I$.
\end{lemma}
\begin{proof}
Let $\tau,\sigma$ be the respective names and take $p\in G$ forcing
$\tau=\sigma$. By Lemma~\ref{restblocks} we can assume
$p=p\res(F\cup F')$. Put
\[
     C=F\cap F',\qquad
     E_0=E\cup E'\cup\bigcup_{j\in F\cup F'}\ran(u_j^p).
\]
We verify \eqref{compatible} for $h=(g,\pi)\in H(E_0,C)$. Suppose
$p,hp$ are compatible and let $q\leq p\cup hp$. Choose a block
preserving injection $v:F\to J$ fixing $C$, taking $F\setminus C$
to fresh indices outside $F,F',\pi[F],\pi[F']$ and the indices
used by $q$.

Let $d_1,d_2$ act identically on point indices and extend the
following partial permutations on enumeration indices.
\[
\begin{array}{c|cc}
     & F & F'\\ \hline
 d_1 & v & \id\\
 d_2 & v & \pi\res F'
\end{array}
\]
These prescriptions agree on $C$ and are one-to-one. The conditions
$q,d_1p,d_2p$ are jointly compatible. At fresh indices the two
copies agree. Elsewhere their information comes from $p$ and $hp$,
since $g$ fixes all the values specified by the $u_j^p$'s.
Their union forces
\[
 \tau=\sigma=d_1\sigma=d_1\tau=d_2\tau=d_2\sigma=h\sigma=h\tau.
\]
Here $d_1\sigma=\sigma$, $d_1\tau=d_2\tau$ and $d_2\sigma=h\sigma$
are equalities of names by the given supports. Since $q$ was
arbitrary, \eqref{compatible} follows. Apply Lemma~\ref{patch}.
\end{proof}

\begin{lemma}\label{remove}
Put $I[F]=\bigcup_{n\in b[F]}I_n$. If $(E,F)$ represents $x$,
then so does $(E\setminus I[F],F)$.
\end{lemma}
\begin{proof}
Let $\tau$ be a witnessing name. For each $i\in E\cap I[F]$ choose
some $j\in F$ in the same block. Take one $p\in G$ which puts each
such $i$ in the range of the corresponding $u_j^p$. If
$h=(g,\pi)\in H(E\setminus I[F],F)$ and $p,hp$ are compatible,
then $u_j^p(k)=i$ and $\pi j=j$ imply $g(i)=i$. Thus $h$ fixes
the original support, so $h\tau=\tau$. Lemma~\ref{patch} applies.
\end{proof}

\begin{lemma}[{\cite[Fact~9.2 and Corollary~9.5]{BKL}}]\label{rationals}
For each finite $S\subseteq\Q$ let $L_S$ be its pointwise stabilizer
in $\Aut(\Q,<)$. Then $\langle L_S,L_T\rangle=L_{S\cap T}$ for
all finite $S,T\subseteq\Q$.
\end{lemma}

\begin{lemma}\label{mine}
Suppose that $(E,F)$ and $(E',F)$ represent $x$, and that
$E,E'$ are disjoint from $I[F]$. Then $(E\cap E',F)$ represents $x$.
\end{lemma}
\begin{proof}
Take corresponding names $\tau,\sigma$ and $p=p\res F\in G$
forcing $\tau=\sigma$. Let $L$ consist of the permutations acting
only on point indices outside $I[F]$. All members of $L$ fix $p$.
Consequently
\[
                \{h\in L\mid p\forces h\tau=\tau\}
\]
is a subgroup of $L$, by the symmetry of forcing. It contains the
pointwise stabilizers in $L$ of both $E$ and $E'$, the latter
because $p\forces\tau=\sigma$. By Lemma~\ref{rationals} it contains
the pointwise stabilizer of $E\cap E'$. We need the lemma on only
finitely many blocks, since on all remaining blocks the whole
product of the corresponding groups is already allowed.

Given $h\in H(E\cap E',F)$ write $h=lk$, where $l$ agrees with $h$
on point indices outside $I[F]$ and acts identically elsewhere.
Then $l$ belongs to the displayed subgroup and $k$ fixes the support
of $\tau$. Thus $p\forces h\tau=l\tau=\tau$, and we can apply
Lemma~\ref{patch}.
\end{proof}

\begin{proof}[Proof of Theorem~\ref{rowtwo}]
Given $X\in\N$, take $\alpha$ with $X\subseteq X_\alpha$. Use
Lemma~\ref{records} with the $a_i$'s and $r_j$'s in
\eqref{namesblocks}. For every $x\in X$ there is a least $F_x$
under inclusion among the $F$'s in representations of $x$. Indeed,
take one of least cardinality and intersect it with any other
one, using Lemma~\ref{minf}. With $F_x$ fixed we may delete point
indices in $I[F_x]$ by Lemma~\ref{remove}. Now Lemma~\ref{mine}
gives a least $E_x$ by the same argument.

In $\N$ we read $\widehat F_x$ and $\widehat E_x$ from the ranges
of the tuples in $\rec_\alpha$ by precisely these two minimizations,
first on $D$ and then on $A$. List $\widehat F_x$ in the lexicographic
order of the reals, followed by $\widehat E_x$ in the order $<_A$.
Let $\xi_x$ be the least ordinal in a record for $x$ with this
tuple. Such a record exists by Lemma~\ref{records}(i). By part (ii)
of the same lemma,
\[
       x\longmapsto(\xi_x,\widehat F_x,\widehat E_x)
              \quad\text{maps }X\text{ one-to-one into }\quad
       \theta\times\fin D\times\fin A .
\]
The finite subsets of a linearly ordered set can be ordered by size
and then lexicographically by their increasing enumerations. Thus
$X$ is linearly orderable. Together with Lemma~\ref{norigidblock}
this proves the theorem, using the relative consistency of $\ZFC$
with $\ZF$.
\end{proof}

\section{Four symmetric extensions}\label{levels}

We now construct the models for rows 3--6. The levels of the
construction are suggested by Monro's models \cite{Monro73} and
their presentation in \cite{Shani}. For the argument concerning
linear orders compare also \cite[Sections~6 and~7]{LO}. We carry
out the forcing in one step. There are two parameters, the number
of levels $r\in\{2,3\}$ and a number $\delta\in\{0,1\}$ indicating
whether we add a graph and a family of finite linear orders.

\begin{theorem}\label{fourmodels}
The symmetric extensions $\N_{r,\delta}$ defined below satisfy
$\ZF+\neg\LOP$. Moreover,
\[
 \N_{r,\delta}\models\ALO\quad\text{iff}\quad r=2,\qquad
 \N_{r,\delta}\models\RGP\quad\text{iff}\quad\delta=1.
\]
\end{theorem}

Take disjoint countably infinite sets $I_1,\ldots,I_r$ of indices.
Put $I=\bigcup_{\ell=1}^r I_\ell$ and $J=I\setminus I_1$. The
conditions of $\PP$ assign values at finitely many of the following
coordinates, with different kinds of coordinates distinguished by
tags. Again the order is by extension.
\[
\begin{array}{ll}
\hline
\text{Coordinate}&\text{Possible values}\\ \hline
 (i,n)\in I_1\times\omega & 0,1\\
 (j,i)\in I_2\times I_1 & 0,1\\
 (k,j)\in I_3\times I_2\quad (r=3)&0,1\\
 \{u,v\}\in[J]^2\quad(\delta=1)&0,1\\
 K\in\fin J\setminus\{\emptyset\}\quad(\delta=1)&
                         \text{a linear order on }K\\ \hline
\end{array}
\]
The last coordinate, when used, specifies the entire order on $K$.
Even if $K\subsetneq K'$, the orders on $K$ and $K'$ need not agree
on $K$. The group $\G=\prod_{\ell=1}^r\Sym(I_\ell)$ permutes the
indices, leaving the natural number coordinates and bit values
unchanged and transporting each order to the image of its domain.
We use finite supports as in Section~\ref{supports}.

Let $G$ be generic, put $g=\bigcup G$, and write
$\N=\N_{r,\delta}$ for the symmetric extension. Let
\[
\begin{aligned}
 d_i&=\{n\in\omega\mid g(i,n)=1\}, & D&=\{d_i\mid i\in I_1\},\\
 b_j&=\{d_i\mid g(j,i)=1\},       & B&=\{b_j\mid j\in I_2\},\\
 c_k&=\{b_j\mid g(k,j)=1\},       & C&=\{c_k\mid k\in I_3\}.
\end{aligned}
\]
Omit the last line when $r=2$. Write $U=B$ if $r=2$ and
$U=B\cup C$ if $r=3$. We call the members of $U$ upper level
points. For $i\in I$ let $a_i$ denote the corresponding point
$d_i$, $b_i$ or $c_i$.

In each of the first $r$ matrices we can separate two rows by a
fresh column and put arbitrarily many $1$'s in each row. By density
the points of a level are distinct and those of successive levels
have ranks $\omega,\omega+1$ and, if present, $\omega+2$.

When $\delta=1$ the coordinates indexed by $[J]^2$ give the
symmetric relation
\[
  E=\{(a_u,a_v)\mid u,v\in J,\ u\ne v,\ g(\{u,v\})=1\}
       \subseteq U^2.
\]
The last coordinates give a linear order $\prec_W$ on each
nonempty finite $W\subseteq U$.

The names satisfy $\pi\dot a_i=\dot a_{\pi i}$ for $\pi\in\G$.
For example, use $(p,\dot d_i)$ in $\dot b_j$ whenever $p(j,i)=1$.
Thus each of these names is supported by its own index, and the
names for the levels, the graph and the family of local orders
have empty support.

For a finite $S\subseteq I$ let $p\res S$ keep the coordinates
of $p$ all of whose indices belong to $S$. Here the $n$ in $(i,n)$
is not counted as an index.

\begin{lemma}\label{restrict}
If all the names occurring as parameters in $\varphi$ are supported
by $S$ and $p\forces\varphi$, then $p\res S\forces\varphi$.
\end{lemma}

\begin{proof}
Given $q\leq p\res S$, move the indices of $p$ outside $S$ to
fresh indices in the same levels, fixing $S$ pointwise. All
coordinates shared by the image of $p$ and $q$ are then in
$p\res S$. Thus $q$ is compatible with a condition forcing $\varphi$.
\end{proof}

Let $P$ be a finite subset of $D\cup U$. The \emph{type} of a
finite tuple $\bar u$ of upper level points over $P$ records the
levels, equalities and memberships between successive levels on
$P\cup\ran(\bar u)$. When $\delta=1$ we also record the edges of
$E$ and the local order on every nonempty subset of the upper level
points in this finite set. The elements of $P$ are named individually.
We write $\tp(\bar u/P)$ for this type. For tuples of a fixed
length there are only finitely many types over $P$.

\begin{lemma}\label{indisc}
Suppose $P=\widehat S$ and $\tp(\bar u/P)=\tp(\bar v/P)$. If
$\bar\tau$ is a tuple of names supported by $S$, then for every
formula $\varphi$,
\[
 \V[G]\models\varphi(\bar u,\bar\tau^G)
       \quad\Longleftrightarrow\quad
 \V[G]\models\varphi(\bar v,\bar\tau^G).
\]
Ground model parameters may be used as well.
\end{lemma}

\begin{proof}
Take $p\in G$ forcing the formula for $\bar u$, using its canonical
names. By Lemma~\ref{restrict} we may retain only the indices in
$S$ and those of $\bar u$. The correspondence taking $\bar u$ to
$\bar v$ and fixing $P$ gives a finite map of indices which extends
to a member of $\G$ in $\V$. The image condition still agrees
with $g$. Indeed, no real coordinate was moved and all the other
coordinates are accounted for by the type. The image condition is
finite, so it belongs to $G$. The converse follows by symmetry.
\end{proof}

We use this lemma in the full extension. Membership in given sets,
values of given functions, and comparisons in given linear orders
are absolute between $\N$ and $\V[G]$. In particular it will be
important to express comparisons in terms of parameters for which
we know supports.

We shall repeatedly use the following finite extension property.
Given finitely many old points we may add finitely many new upper
level points, specifying their levels and all the allowed data
involving them over the old points. We can avoid any further finite
set. For fixed old indices and a fixed prescription, conditions
realizing it at some fresh indices are dense. Indeed, given a
condition, use indices outside it and fill in the new coordinates.
The indices and prescriptions in each application are finite
ground model objects. This accounts also for prescriptions obtained
by copying the actual type of a tuple in the extension.

\begin{lemma}\label{intersect}
If $S,T\subseteq I$ both represent $x\in X_\alpha$, then $S\cap T$
represents $x$.
\end{lemma}

\begin{proof}
Let $\tau,\sigma$ be corresponding names. By Lemma~\ref{restrict}
choose $p=p\res(S\cup T)\in G$ forcing $\tau=\sigma$. Let
$K=S\cap T$. We verify \eqref{compatible} for $H=\fix(K)$.

Fix $h\in H$ with $p,hp$ compatible and take $q\leq p\cup hp$.
Make labeled copies $S^*,T^*$ of $S,T$, keeping $K$ pointwise
fixed and using mutually distinct fresh indices elsewhere. Avoid
$S\cup T\cup h[S]\cup h[T]$ and all indices used by $q$ outside
$K$. Consider the following five ways of mapping the two sets,
where each entry specifies the images of the individual labels.
\[
\begin{array}{c|ccccc}
          &\id&g_1&g_2&g_3&h\\ \hline
 S        &S&S^*&S^*&h[S]&h[S]\\
 T        &T&T&T^*&T^*&h[T]
\end{array}
\]
Each column extends to a group element as the two maps agree on
$K$ and have disjoint images elsewhere.

We claim that $q,g_1p,g_2p,g_3p$ have a common extension.
The parts of the last three conditions using no fresh indices
come from $p\res T$, $p\res K$ and $(hp)\res h[S]$, respectively.
All are in $q$. A coordinate using a fresh index can be shared
only by adjacent columns. If it uses a new index of $S^*$, then
all its indices, when shared, lie in $S^*$, and the two columns
agree on their labels. The same holds for $T^*$. This includes
the coordinates specifying an order on an entire finite set.

The union of the four conditions forces
\[
 \tau=\sigma=g_1\sigma=g_1\tau=g_2\tau=g_2\sigma
            =g_3\sigma=g_3\tau=h\tau.
\]
Indeed each column gives the equality of the images of $\tau$
and $\sigma$, and consecutive columns agree on one of their
supports. By the arbitrariness of $q$, \eqref{compatible} follows.
Apply Lemma~\ref{patch}.
\end{proof}

For a fixed $x$, take a representation of least size. By the
preceding lemma it is included in every representation of $x$.
The next question is how to enumerate its upper level points.

\begin{lemma}\label{code}
In $\N$, for each $\alpha$ there is an injection
\begin{equation}\label{longcode}
          x\longmapsto(\xi_x,F_x,W_x,T_x)\qquad(x\in X_\alpha),
\end{equation}
where $\xi_x<\theta$ for some ordinal $\theta$, $F_x\in\fin D$,
$W_x\in\fin U$, and $T_x$ is a nonempty set of enumerations of
$W_x$ without repetitions. If $\delta=1$, there is also an injection
\begin{equation}\label{shortcode}
          X_\alpha\longrightarrow\theta\times\fin D\times\fin U .
\end{equation}
Both maps can be used in Lemma~\ref{indisc} without adding to the
support of the parameters.
\end{lemma}

\begin{proof}
Use $\rec_\alpha$ of Lemma~\ref{records}. For $x\in X_\alpha$ the
ranges of the tuples in the records for $x$ are closed under
intersection by Lemma~\ref{intersect}. Any one of least cardinality
is therefore contained in all the others. Write this least range
as $F_x\cup W_x$, separating the points in $D$ from those in $U$.

Consider the records with this range in which $F_x$ is listed first
in the lexicographic order of the reals. Allow all enumerations of
$W_x$ after this initial part. Take the least ordinal $\xi_x$ among
these records and let $T_x$ consist of all the enumerations of $W_x$
occurring in them with ordinal $\xi_x$. Two equal codes now give
two records with the same ordinal and the same tuple, by using
any one enumeration in their common $T_x$. This suffices by
Lemma~\ref{records}(ii). No choice of enumerations for all $x$ is
involved. If $W_x=\emptyset$, $T_x$ contains just the empty tuple.

When $\delta=1$, insist instead that $W_x$ be enumerated in the
order $\prec_{W_x}$ if nonempty. Use the least ordinal among these
records. Now this ordinal, $F_x$ and $W_x$ determine the tuple and
hence $x$, proving \eqref{shortcode}.

All of these instructions are absolute between $\N$ and $\V[G]$.
They involve the given record relation, the levels, finite tuples,
comparisons of reals and ordinals, and, for \eqref{shortcode}, the
given family of local orders. Each parameter has a name with empty
support. Thus we may expand any use of the maps into these definitions
when applying Lemma~\ref{indisc}.
\end{proof}

\section{Linear orders in the four extensions}\label{linear}

Even with local orders on $U$, we can arrange comparisons cyclically.

\begin{lemma}\label{cycle}
Let $Z$ be a set of quadruples of the form \eqref{longcode} with a
strict linear order $<$. Suppose that membership in $Z$ and comparison
by $<$ are given by formulas as in Lemma~\ref{indisc} with parameter
set $P$. If $(\xi,F,W,T)\in Z$, then $W\subseteq P$.
\end{lemma}
\begin{proof}
Suppose that $W_0=W\setminus P$ is nonempty. Put $Q=P\cup F$.
List $W_0$ as a tuple $\bar w_0$ and make two disjoint copies
$\bar w_1,\bar w_2$ over $Q$ with fresh ranges $W_1,W_2$. We
can require that
\begin{equation}\label{triple}
 \tp(\bar w_0,\bar w_1/Q)=\tp(\bar w_1,\bar w_2/Q)
                         =\tp(\bar w_2,\bar w_0/Q).
\end{equation}
Indeed, copy the type over $Q$ on each of the two new tuples.
Between distinct copies prescribe no memberships and no edges.
If $\delta=1$, consider a local order whose domain meets exactly
two copies. Order its points from $Q$ first according to one fixed
listing, then its points from the first copy and finally its points
from the second, using the cyclic orientation in \eqref{triple}
and the given tuple positions. A set meeting all three copies may
be ordered arbitrarily. Each coordinate receives only one
prescription. The finite extension property gives the desired tuples.

Let $\pi_i$ take $W_0$ to $W_i$ according to these lists and fix
$W\cap P$ pointwise. Put
\[
 z_i=(\xi,F,(W\cap P)\cup W_i,\{\pi_i\circ t\mid t\in T\}).
\]
Here $\pi_0$ is the identity on $W$. In applying Lemma~\ref{indisc}
we can refer to the enumerations in $T$ by a finite set of lists
of positions, keeping the entries from $P$ fixed. Such lists belong to the ground model. Hence all three $z_i$
belong to $Z$, and
\[
                  z_0<z_1,\qquad z_1<z_2,\qquad z_2<z_0
\]
have the same truth value. The $z_i$'s are distinct, so either
truth value contradicts linearity.
\end{proof}

\begin{corollary}\label{notlop}
In each of the four models $B$ cannot be linearly ordered.
\end{corollary}
\begin{proof}
If a name for an ordering of $B$ has support corresponding to $P$,
identify $b\in B$ with
$(0,\emptyset,\{b\},\{\seq b\})$. Lemma~\ref{cycle} would give
$B\subseteq P$.
\end{proof}

\begin{lemma}\label{two}
If $r=2$, then $\N\models\KWP_2+\ALO$.
\end{lemma}
\begin{proof}
Work in $\N$. For a given set $X$ take the codes of
Lemma~\ref{code} for a common $\alpha$ and $\theta$.
Now each member of $W_x$ is a subset of $D$. Write $\bar f_x$
for the increasing enumeration of $F_x$. For every $\bar b\in T_x$
and every $\bar d\in D^{<\omega}$ take the record
\begin{equation}\label{trace}
 \left(\xi_x,\bar f_x,k,\bar d,
             \big(\ind_{b_i}(d_j)\big)_{i<k,\,j<m}\right),
 \qquad k=\lh(\bar b),\quad m=\lh(\bar d).
\end{equation}
Let $H_x$ be the set of all these records. Apart from $\xi_x$,
a record consists of finite lists of reals and finite numerical
data. Code these uniformly by a real $s$ using a pairing function
on $\omega$. Then the whole record is coded by
$\{\xi_x\}\cup\{\theta+n\mid n\in s\}\subseteq\theta+\omega$.

To see that $H_x$ determines $T_x$, suppose that $H_x=H_y$.
The ordinals, lower level tuples and lengths $k$ agree. If
$\bar b\in T_x\setminus T_y$, then for each $\bar c\in T_y$
there is a coordinate at which $b_i\neq c_i$. Choose a real
from the symmetric difference for each $\bar c$, using only
finitely many choices, and list the chosen reals as $\bar d$.
The corresponding record \eqref{trace} belongs to $H_x$ and
cannot belong to $H_y$. This is impossible. The converse
inclusion is identical. The range of any tuple in $T_x$ recovers
$W_x$. We have therefore obtained an injection of $X$ into
$\Pow(\Pow(\theta+\omega))$. Apply Fact~\ref{kwp}.
\end{proof}

\begin{lemma}\label{three}
If $r=3$, then in $\N$ every family $(L_c)_{c\in C}$ of linear
orders has only finitely many isomorphism types. In particular,
$\N\models\neg\ALO$.
\end{lemma}
\begin{proof}
Let $P$ correspond to a support of a name for the whole family.
Choose $\alpha$ large enough that all elements of the fields of
the orders belong to $X_\alpha$. Transfer each $L_c$ by the
same map $e$ of \eqref{longcode} to an order $<_c$ on $Z_c$.
By Lemmas~\ref{code} and~\ref{cycle},
\begin{equation}\label{upperbound}
        (\xi,F,W,T)\in Z_c\quad\Longrightarrow\quad
                                 W\subseteq P\cup\{c\}.
\end{equation}

Take distinct $s,t\in C\setminus P$ of the same type over $P$. They still
have the same type when we add any finite number of points of
$D$ to $P$. Indeed, $C$ and $D$ are separated by the intervening
level $B$, and the graph and local orders involve only upper level
points. This is where the third level is used.

Let $\pi$ interchange $s$ and $t$ on $U$ and fix all other points. On codes define
\[
       \pi_*(\xi,F,W,T)=(\xi,F,\pi[W],\{\pi\circ u\mid u\in T\}).
\]
For a code in $Z_s$, add its $F$ to the parameters. By
\eqref{upperbound} the only upper level point outside $P$ which
may occur is $s$. Lemma~\ref{indisc} therefore gives
$\pi_*[Z_s]\subseteq Z_t$. For two codes add both finite sets of
reals to the parameters and apply the same lemma to comparison.
By symmetry $\pi_*$ maps $Z_s$ isomorphically onto $Z_t$.

The transposition $\pi$ and the operation on codes belong to $\N$. If $e_c$ denotes the restriction of $e$ to the
field of $L_c$, the map
\[
                  e_t^{-1}\circ(\pi_*\res Z_s)\circ e_s
\]
belongs to $\N$ and takes $L_s$ isomorphically onto $L_t$.
We have used no action of the forcing group on the universe of
the symmetric extension.

There are only finitely many types of a single point over $P$,
and only finitely many exceptions in $P\cap C$. Thus the quotient
of $C$ by $s\sim t$ iff $L_s\cong L_t$ in $\N$ is finite. Since
$C$ is infinite, the result follows.
\end{proof}

\section{Rigid relations in the four extensions}\label{rigid}

If $\delta=0$, let $H$ be the highest level, namely $B$ for $r=2$
and $C$ for $r=3$. Given a binary relation on $H$ in $\N$, let
$P$ correspond to a support of a name for it. Take distinct
$s,t\in H\setminus P$ of the same type over $P$. There are no coordinates
between two points of $H$. Thus interchanging $s,t$ preserves
the type of every ordered pair of points in $H$ over $P$. The transposition
belongs to $\N$, so Lemma~\ref{indisc} shows that the relation is
not rigid.

Suppose henceforth that $\delta=1$. By \eqref{shortcode} we have
to put a rigid relation on every subset in $\N$ of
$\theta\times\fin D\times\fin U$. We treat the last two coordinates
separately.

\begin{lemma}\label{lower}
In $\N$ there is a linear order $\sqsubset$ on $\fin D$ such that
no suborder admits an infinite strictly decreasing sequence.
In particular every suborder is rigid.
\end{lemma}
\begin{proof}
Order the finite sets first by size and then lexicographically by
their increasing enumerations in the lexicographic order on $D$.
In fact, every $f:\omega\longrightarrow\fin D$ in $\N$ has finite
range. Let $S$ support a name for $f$. If $d_i\in F=f(n)$ with
$i\notin S$, take $p\in G$ forcing the equality, using the canonical
name for the finite set $F$. Transpose $i$ with a fresh $j$ of
the same level outside $S$ and all indices in $p$ and $F$. The
conditions $p$ and its image are compatible, since every coordinate
involving $i$ is moved to one involving $j$. Yet they assign to
$f(n)$ two finite sets which are forced to be different. Thus every
value of $f$ is a subset of $\widehat S\cap D$.

Finally, a nonidentity order automorphism of a suborder would give
a strictly decreasing sequence by iterating it or its inverse at a
point which it moves.
\end{proof}

We use the graph $(U,E)$ to obtain rigid graphs on certain
families of finite subsets of $U$, even when the members of a
family overlap.

\begin{lemma}\label{upper}
Let $P\subseteq D\cup U$ be finite, $n>0$, and
$\emptyset\ne\BB\subseteq[U\setminus P]^n$ in $\N$. Suppose that
whenever two tuples of distinct points have the same type over
$P$, their ranges either both belong to $\BB$ or both fail to
belong to $\BB$. Then $\BB$ has at least two members and the
graph $(\BB,\sim_E)$ defined below is rigid in $\N$.
\begin{equation}\label{complete}
 A\sim_E A'\quad\Longleftrightarrow\quad
 A\cap A'=\emptyset\quad\land\quad A\times A'\subseteq E.
\end{equation}
\end{lemma}

The relation $\sim_E$ is symmetric since $E$ is symmetric. The
disjointness condition makes \eqref{complete} independent of the
diagonal of $E$.

\begin{proof}
Copy any member of $\BB$ over $P$, using a disjoint set of points,
to get a second member. Let $f$ be an automorphism of the graph
in $\N$ and enlarge $P$ to a finite $Q$ containing the points
corresponding to a support of a name for $f$. For every $T\in\BB$,
\begin{equation}\label{twoincl}
                 f(T)\subseteq T\cup Q,\qquad
                 f^{-1}(T)\subseteq T\cup Q .
\end{equation}
Indeed, if $a\in f(T)\setminus(T\cup Q)$, copy $a$ over $T\cup Q$
to a new point outside $f(T)$. By Lemma~\ref{indisc} this point is
also in $f(T)$, a contradiction. The other inclusion follows by
applying the same argument to $f^{-1}$, which is determined by $f$.

If $T\cap Q=\emptyset$, apply the second inclusion of
\eqref{twoincl} to $f(T)$. Then $T\subseteq f(T)$ and the two sets
have the same finite size. Hence $f(T)=T$.

Suppose now that $f(A)=A'\ne A$ and take $c\in A'\setminus A$.
Copy $A$ over $P$ to a new set $T$ disjoint from $Q\cup A\cup A'$.
Require every point of $T$ to be adjacent to all points of $A$
and nonadjacent to $c$. This is possible since $A$ and $A'$ are
disjoint from $P$. Then $T\in\BB$ and $f(T)=T$, whereas $T\sim_E A$
and $T\not\sim_E A'$. This is a contradiction.
\end{proof}

\begin{lemma}\label{combine}
For $\delta=1$ every set in $\N$ carries a rigid binary relation
in $\N$.
\end{lemma}

\begin{proof}
It suffices to consider $Y\subseteq\theta\times\fin D\times\fin U$
in $\N$. Fix $P$ corresponding to a support of a name for $Y$.
For $y=(\xi,F,W)\in Y$ put
\[
       \lambda(y)=(\xi,W\cap P,|W\setminus P|),\qquad
       T(y)=W\setminus P .
\]
Call the points with a common $\lambda$ a layer. Well-order the
layers lexicographically, using any one well-order of the finite
set $\Pow(P\cap U)$ in the middle coordinate. Within a layer the
points with the same $T$ form a fiber. The coordinate $F$ alone
distinguishes points in a fiber, so we may order it by $\sqsubset$.

For a nonempty layer with last coordinate $n>0$ let
\[
        \BB_\lambda=\{T(y)\mid y\in Y,\ \lambda(y)=\lambda\}.
\]
Membership in $\BB_\lambda$ uses only $Y$, points in $P$ and
ordinals as parameters. By Lemma~\ref{indisc} it satisfies the
hypothesis of Lemma~\ref{upper}. Thus there are at least two fibers
in this layer, and \eqref{complete} gives a rigid graph on their
indices. A layer with $n=0$ consists of one fiber.

Define $R\subseteq Y^2$ on distinct points as follows, leaving
the diagonal empty.
\begin{enumerate}[label=(\roman*)]
\item In different layers, draw one edge from the earlier to the
later layer.
\item In the same fiber, draw one edge from the smaller to the
larger point in the order $\sqsubset$.
\item For $x,y$ in distinct fibers of the same layer, put $xRy$
iff $T(x)\sim_E T(y)$.
\end{enumerate}

By symmetry of $\sim_E$, case (iii) gives either both directions
or neither. Cases (i) and (ii) give exactly one direction.
For distinct $x,y$ put
\[
                 x\sim y\quad\text{iff}\quad
                           (xRy\longleftrightarrow yRx).
\]
Then $x\sim y$ iff they lie in different fibers of the same layer.
The isolated points of $\sim$ are precisely the points of the
layers with $n=0$. On these points $R$ is a well-ordered sum of
suborders of $\sqsubset$. A strictly decreasing sequence would
eventually stay in one layer, contrary to Lemma~\ref{lower}.
Hence these points are fixed individually.

The remaining layers are exactly the nonsingleton connected
components of $\sim$, since each contains at least two fibers.
The directed edges between them recover their well-order. Thus
each such layer is preserved. In it two points lie in one fiber
iff they are equal or are not related by $\sim$. The edges in
both directions between fibers give exactly the rigid graph of
Lemma~\ref{upper}, so each fiber is preserved. Finally every
point is fixed by Lemma~\ref{lower}. This proves rigidity.
\end{proof}

\begin{proof}[Proof of Theorem~\ref{fourmodels}]
Corollary~\ref{notlop} gives $\neg\LOP$ in all four models.
Lemmas~\ref{two} and~\ref{three} settle $\ALO$. The argument at
the beginning of this section and Lemma~\ref{combine} settle
$\RGP$. All four models satisfy $\AF$ and hence $\ARG$.
\end{proof}

\section{A tree of Quine atoms}\label{atoms}

It remains to deal with the two rows in which $\ARG$ fails. We
shall prove the following result.
\begin{theorem}\label{seven}
$\Con(\ZF)\Longrightarrow\Con(\ZF^-+\ALO+\neg\ARG)$.
\end{theorem}

We adapt the tree construction in \cite[proof of Theorem~11]{CJ}.
Here we want the children of a node to be
linearly ordered, with different nodes having non-isomorphic orders
of children. At the same time we want sufficiently many permutations
to rule out an assignment of mutually non-isomorphic rigid graphs.
We use translations of the rationals for both purposes.

Work in a ground universe of $\ZFC$ and put
\[
             T=(\omega\times\Q)^{<\omega}.
\]
For $s\in T$ let $a_s$ be a Quine atom, i.e., $a_s=\{a_s\}$, with
distinct atoms for distinct nodes. We explain precisely how these
sets are obtained. Write
\[
       A_m=\{a_s\mid\lh(s)=m\},\qquad
       A_{\leq m}=\bigcup_{j\leq m}A_j,\qquad
       A=\bigcup_{m<\omega}A_m.
\]

For each $s\in T$ start with a code $(0,s)$ for $a_s$, with itself
as its sole member. At a successor stage adjoin, for each subset
$C$ of the codes so far obtained, the code $(1,C)$ with members
exactly the elements of $C$, except when $C=\{a_s\}$ for some $s$.
In this last case we already have the code $a_s$. Take unions at
limits. Each set of codes is bounded in the stages of this
construction by replacement in the ground universe, and hence is
represented by a unique code. In what follows we use set notation
for the membership relation just defined. In particular the index
$s$ is no part of the membership structure of $a_s$.

Every permutation of $A$ extends uniquely to an automorphism of
this universe of codes. The action on an atom is given and on
the other objects we put $g(x)=\{g(y)\mid y\in x\}$ by recursion
on the stages. Let
\[
                    \kerq(x)=A\cap\trcl(\{x\})
\]
be the kernel of $x$. Two permutations which agree on $\kerq(x)$
have the same action on $x$, by the same recursion.

For $s\in T$, $k<\omega$ and $r\in\Q$ the substitution
\[
          s\cat\seq{(k,q)}\cat u
            \longmapsto s\cat\seq{(k,q+r)}\cat u
             \qquad(q\in\Q,\ u\in T)
\]
fixing all other nodes induces a permutation $t_{s,k,r}$ of $A$.
Thus a translation moves a whole family of subtrees. Let $\G$ be
the group generated by these permutations, using finite products.
Each $g\in\G$ preserves height, the initial segment relation and
the lexicographic order on each level. Writing $g(a_s)=a_{g(s)}$,
we have
\begin{equation}\label{translations}
 g(s\cat\seq{(k,q)})=g(s)\cat\seq{(k,q+c_g(s,k))}
\end{equation}
for a function $c_g:T\times\omega\to\Q$ with finite support.
This holds for the generators and is preserved by composition since
$c_{gh}(s,k)=c_h(s,k)+c_g(h(s),k)$.

For $S\subseteq A$ let $\fix(S)$ be its pointwise stabilizer in
$\G$. As usual, $x$ is symmetric if it is fixed by $\fix(S)$ for
some finite $S\subseteq A$, called a support of $x$, and hereditarily
symmetric if every member of $\trcl(\{x\})$ is symmetric. Put
\[
 \M=\{x\mid x\text{ is hereditarily symmetric and }
                   (\exists n<\omega)\ \kerq(x)\subseteq A_{\leq n}\}.
\]
This class is preserved by $\G$. Every $A_{\leq n}$ is in $\M$,
though no set in $\M$ contains all the atoms. All well-founded
sets of the ground universe have their usual copies in $\M$.

\begin{lemma}\label{model}
$\M\models\ZF^-$.
\end{lemma}
\begin{proof}
The class $\M$ is transitive for the membership relation on the
codes, so extensionality follows from uniqueness of the codes.
The empty set, infinity, pairing and union are immediate. For
$x\in\M$, all subsets of $x$ belonging to $\M$ form a set in
the ambient universe of codes. It is supported by any support of
$x$ and its kernel is included in $\kerq(x)$. This gives the power
set in $\M$. For separation, relativize the defining formula to
$\M$. The union of supports of the given set and the parameters
supports the resulting subset.

For replacement, first note that the transposition $\pi$ of
\emph{any} two atoms $a,b$ preserves $\M$, even if $\pi\notin\G$.
If $S$ supports $x$, then $S\cup\{a,b\}$ supports $\pi(x)$,
since every permutation fixing $a,b$ commutes with $\pi$. This
applies also to each member of $\trcl(\{x\})$. Interchanging two
atoms preserves boundedness of the heights in a kernel.

Suppose that in $\M$ a formula with parameters $\bar p$ assigns
to each $x\in X$ a unique $y$. Let
\[
                        K=\kerq(X)\cup\bigcup_i\kerq(p_i).
\]
If $a\in\kerq(y)\setminus K$, take an atom $b$ higher than all
atoms in $K\cup\kerq(y)$. The transposition of $a,b$ fixes $x$
and the parameters but changes the kernel of $y$, contradicting
uniqueness. Thus $\kerq(y)\subseteq K$ for every value $y$.

The class of codes, its membership relation and $\M$ are definable
in the ground universe. By replacement there, applied to the
relativized formula, we can collect all the values. Their set has
kernel included in $K$ and is supported by any common finite support
of $X,\bar p$. All its elements are hereditarily symmetric, so this
set belongs to $\M$.
\end{proof}

For $a=a_s$ denote the set of its children by
\[
             B_a=\{a_{s\cat\seq{(k,q)}}\mid k\in\omega,\ q\in\Q\}.
\]
Order $B_a$ lexicographically by $(k,q)$. For every fixed $n$,
the family of these orders indexed by $a\in A_{\leq n}$ belongs
to $\M$. It is fixed by $\G$ and its kernel is included in
$A_{\leq n+1}$. Similarly the order on $A_{\leq n}$ by height
and then lexicographically within each level belongs to $\M$.

\begin{lemma}\label{children}
For distinct $a,b$ there is no injection of $B_a$ into $B_b$ in $\M$.
\end{lemma}
\begin{proof}
Suppose $f:B_a\to B_b$ is such an injection with finite support
$S$. Write $a=a_s$. Choose $k$ so that all the subtrees rooted
at the children of $a$ in block $k$ miss $S\cup\{b\}$. Each point
to be avoided excludes at most one $k$. Then $t=t_{s,k,1}$ fixes
$f$ and fixes $B_b$ pointwise. Indeed, if $b$ is a descendant of $a$, it lies
in a different block. If $b$ is an ancestor of $a$, its children
have height at most that of $a$. For incomparable nodes the
subtrees are disjoint. But for a child $u$ in block $k$ we have $tu\ne u$ and
\[
                    f(tu)=(tf)(tu)=t(f(u))=f(u),
\]
a contradiction.
\end{proof}

\begin{lemma}\label{surj}
For every $X\in\M$ there are in $\M$ an $n<\omega$, an ordinal
$\theta$ and a surjection
\[
          p:D\longrightarrow X,\qquad
          D\subseteq\theta\times(A_{\leq n})^{<\omega}.
\]
\end{lemma}
\begin{proof}
Take $n$ such that $\kerq(X)\subseteq A_{\leq n}$. Every $x\in X$
has a finite support included in $A_{\leq n}$. To see this, truncate
each node of an arbitrary finite support at length $n$ if it is
longer. If $g$ fixes the truncated support, retain the action of
$g$ through level $n$ and leave the suffix following level $n$
unchanged. This gives a member of $\G$, as is seen by omitting
from a product for $g$ every generator $t_{s,k,r}$ with
$\lh(s)\geq n$. It fixes the original support and agrees with $g$
on $\kerq(x)$.

Let $S$ support $X$ and put $H=\fix(S)$. In the ground universe
enumerate the $H$-orbits in $X$ by an ordinal $\theta$, choosing
a representative $x_\xi$ and a tuple $\bar a_\xi$ listing a
truncated support for it. Put
\[
                   p(\xi,h\bar a_\xi)=h x_\xi\qquad(h\in H).
\]
Two elements giving the same tuple have the same action on $x_\xi$.
Thus $p$ is a well-defined surjection on the indicated domain.
Its graph is fixed by $H$, its members are hereditarily symmetric
and its kernel is included in $A_{\leq n}$. Hence $p\in\M$.
The sequence of representatives need not be in $\M$.
\end{proof}

\section{Linear orders and rigid graphs in the tree model}\label{tree}

\begin{lemma}\label{aloat}
$\M\models\ALO$.
\end{lemma}
\begin{proof}
Work in $\M$. Given $X$, take $n,\theta,D,p$ as in
Lemma~\ref{surj}. For $\xi<\theta$ let
$D_\xi=\{\bar a\mid(\xi,\bar a)\in D\}$. Order $D_\xi$ first by
length and then lexicographically, using the given order on
$A_{\leq n}$. We can use the whole family of child orders at once,
since only the first $n+1$ levels of children are needed.

For each $x\in X$ we shall describe its fiber under $p$ by a
colored linear order. Let $P_i$ be one point of color $i$ and
let $(B_a)_4$ denote the order on $B_a$ with every point colored
$4$. Put $\epsilon_x(\xi,\bar a)=1$ if $p(\xi,\bar a)=x$ and
$\epsilon_x(\xi,\bar a)=2$ otherwise. Form the sum
\[
 C_x=\sum_{\xi<\theta}\left[
 P_0+\sum_{\bar a\in D_\xi}
   \left(P_{\epsilon_x(\xi,\bar a)}
            +\sum_{j<\lh(\bar a)}(P_3+(B_{a_j})_4)\right)\right].
\]
All summands are taken in disjoint copies.

Suppose $C_x\cong C_y$ by a color-preserving isomorphism. The points
of color $0$ form a copy of $\theta$, so each ordinal position is
preserved. A point $u$ of color $1$ or $2$ marks a tuple. Its contents
consist of the points $v>u$ for which $(u,v]$ contains no point of
color $0,1$ or $2$. This description applies even when there is no
next tuple. Within the contents, the points of color $3$ form a
finite chain, and the interval of color $4$ belonging to each of them
recovers the corresponding child order. By Lemma~\ref{children}
each entry of the tuple is determined. Thus the tuple at
$(\xi,\bar a)$ can go only to the tuple at that same position.
Its initial color gives
\[
                          p^{-1}[\{x\}]=p^{-1}[\{y\}].
\]
Since $p$ is onto, $x=y$. Apply Lemma~\ref{colors} and replacement
to get the desired family of linear orders.
\end{proof}

There is a difference between distinguishing two orders and making
each of them rigid. For example, translation by $1$ in a single
block of $B_a$, fixing the rest of $B_a$, is an order automorphism
in $\M$. Its graph is supported by $\{a\}$, since all translations
in a block commute. For the action on an arbitrary set in $\M$ we
have to work a little harder. A permutation of the atoms which
fixes a graph as a set need not induce a function belonging to $\M$.

\begin{lemma}\label{descent}
Suppose that $\mathfrak D=(V,E)$ is a rigid graph in $\M$ and
$S$ is a finite support of $\mathfrak D$. Then every member of
$\fix(S)$ fixes $V$ pointwise.
\end{lemma}

\begin{proof}
Choose $N$ with $\kerq(\mathfrak D)\subseteq A_{\leq N}$ and put
\[
              H_m=\fix(S)\cap\fix(A_{\leq m})\qquad(0\leq m\leq N).
\]
We show by downward induction that $H_m$ fixes $V$ pointwise.
This holds for $m=N$ by the kernel bound. Suppose it holds for
$m+1$.

First take $t=t_{s,k,r}\in\fix(S)$ with $\lh(s)=m$. In the ground
universe $t$ induces an automorphism $f_t:V\to V$ by $v\mapsto t(v)$.
We claim that $f_t\in\M$. If $h\in\fix(S\cup\{a_s\})$, then on
the children of $a_s$ in block $k$ the action of $h$ is a translation.
Thus $hth^{-1}$ agrees with $t$ on $A_{\leq m+1}$, and
\[
                         hth^{-1}t^{-1}\in H_{m+1}.
\]
By the induction hypothesis, $hth^{-1}$ and $t$ agree on $V$.
Thus $h(f_t)=f_t$, so $S\cup\{a_s\}$ supports the graph of $f_t$.
As a subset of $V^2$ it has bounded kernel and its elements are
hereditarily symmetric. Hence $f_t\in\M$. Rigidity of $\mathfrak D$
in $\M$ now gives $f_t=\id_V$.

Finally take $g\in H_m$. By \eqref{translations} its action on
level $m+1$ is given by translations on finitely many blocks of
children of nodes at level $m$. Any block on which the translation
is nonzero has no point of $S$ in the subtrees it moves, since $g$
fixes $S$ and preserves initial segments. The product $d$ of the
corresponding local translations therefore fixes $V$ pointwise by
the preceding argument. As $d^{-1}g\in H_{m+1}$, so does $g$.
This finishes the induction. The root is fixed by all of $\G$,
so $H_0=\fix(S)$.
\end{proof}

\begin{proof}[Proof of Theorem~\ref{seven}]
By Lemmas~\ref{model} and~\ref{aloat} it remains to refute $\ARG$.
Put $U=A_1$. If $\M\models\ARG(U)$, then by Lemma~\ref{wrr} there
are in $\M$ a rigid graph $(V,E)$ and an injection $i:U\to V$.
Let $S$ be a common finite support of the graph and $i$. Take
a nonzero translation $t$ at the root in a block whose subtrees
avoid $S$, and let $a$ be a child of the root in this block.
Since $t$ fixes $i$ and, by Lemma~\ref{descent}, fixes $V$
pointwise, we have
\[
                   i(ta)=t(i(a))=i(a),\qquad ta\ne a ,
\]
contrary to injectivity.
\end{proof}

\section{Proof of the Main Theorem}\label{end}

The only row still to be constructed is row 8. Start with countably
infinitely many Quine atoms $A$ as in Section~\ref{atoms}. Take
$\Sym(A)$ with finite supports and all hereditarily symmetric sets,
this time without the bound on heights. The proof of
Lemma~\ref{model} gives $\ZF^-$. For replacement the range obtained
in the ground universe is supported by the union of supports of the
parameters and the domain. There is no further condition on its
kernel. In this model $A$ itself is a set.

Let $(M_a)_{a\in A}$ be any family of linear orders or of graphs,
with finite support $S$. For two distinct $a,b\in A\setminus S$
let $\pi$ interchange $a$ and $b$ and fix all other atoms.
Since $\pi$ fixes the family, $\pi(M_a)=M_b$. Its action on the
underlying set of $M_a$ is an isomorphism onto $M_b$. This map is
in the model. Indeed $S\cup\{a,b\}$ supports its graph, since
permutations fixing $a$ and $b$ commute with $\pi$. Thus the family contains two isomorphic members. By definition
$\ALO(A)$ and $\ARG(A)$ both fail, and the positive implications
give $\neg\LOP$ and $\neg\RGP$.

\begin{proof}[Proof of the Main Theorem]\phantomsection\label{proofmain}
The three implications follow from Corollary~\ref{pos} and
Lemma~\ref{wrr}. A well-order is rigid, which gives row 1 in
$\ZFC$. Theorem~\ref{rowtwo} gives row 2. In Theorem~\ref{fourmodels}
the values
\[
              (r,\delta)=(2,1),(2,0),(3,1),(3,0)
\]
give rows 3, 4, 5 and 6, respectively. Theorem~\ref{seven} gives
row 7 and the preceding construction gives row 8. These are
relative consistency arguments. The forcing constructions use
the forcing theorem over $\ZFC$, and the two classes of codes
are definable interpretations in $\ZFC$, with the axioms verified
scheme by scheme. We use $\Con(\ZF)\Rightarrow\Con(\ZFC)$ throughout.

Suppose that $\ARG$ is false. Then $\LOP$ and $\RGP$ are false
and there are two possibilities for $\ALO$. If $\ARG$ and $\LOP$
are true, $\ALO$ is true and there are two possibilities for $\RGP$.
Finally, if $\ARG$ is true and $\LOP$ is false, there are four
possibilities for the pair $(\ALO,\RGP)$. These are exactly the
eight rows of the table.

Any propositional formula which does not follow from the three
implications is false on at least one of these rows. By the
corresponding relative consistency result it cannot be proved
in $\ZF^-$, assuming $\Con(\ZF)$. With foundation added, the
only additional requirement is $\ARG$, since the first six rows
are all consistent with $\ZF$.
\end{proof}

\bibliographystyle{amsalpha}
\bibliography{main}

\end{document}